\documentclass[10pt]{amsart}
\usepackage[letterpaper,textwidth=6.15in,textheight=8.65in,centering]{geometry}

\usepackage[T1]{fontenc}
\usepackage{microtype}
\usepackage{amsmath,amssymb,amsthm,mathtools}
\usepackage{enumitem}
\usepackage{hyperref}

\hypersetup{
  colorlinks=false,
  pdflinkmargin=0.6pt,
  pdfborder={0 0 1},
  linkbordercolor={1 0 0},
  citebordercolor={0 1 0},
  urlbordercolor={0 1 0}
}

\numberwithin{equation}{section}

\newtheorem{theorem}{Theorem}[section]
\newtheorem{proposition}[theorem]{Proposition}
\newtheorem{corollary}[theorem]{Corollary}
\newtheorem{conjecture}[theorem]{Conjecture}
\newtheorem{lemma}[theorem]{Lemma}
\theoremstyle{definition}

\theoremstyle{remark}
\newtheorem{remark}[theorem]{Remark}

\newcommand{\C}{\mathbb C}
\newcommand{\Q}{\mathbb Q}
\newcommand{\R}{\mathbb R}
\newcommand{\Z}{\mathbb Z}
\newcommand{\PP}{\mathbb P}
\newcommand{\OO}{\mathcal O}
\newcommand{\cA}{\mathcal A}

\newcommand{\cP}{\mathcal P}

\newcommand{\DD}{\mathcal D}

\newcommand{\Db}{\mathrm D^b}
\newcommand{\Coh}{\operatorname{Coh}}
\newcommand{\Perf}{\operatorname{Perf}}
\newcommand{\Stab}{\operatorname{Stab}}
\newcommand{\Knum}{K_{\mathrm{num}}}
\newcommand{\Hom}{\operatorname{Hom}}

\newcommand{\Sym}{\operatorname{Sym}}
\newcommand{\rk}{\operatorname{rk}}
\newcommand{\ch}{\operatorname{ch}}
\newcommand{\eps}{\varepsilon}

\title{A counterexample to the mass--Hom bound conjecture}
\author{Zhirui Li}
\date{}
\address{Qiuzhen College, Tsinghua University, Beijing 100084, China}
\email{lizhirui122@gmail.com}

\begin{document}

%
\begin{abstract}
We construct a counterexample to the mass--Hom bound conjecture of Halpern-Leistner and Robotis on Mumford's ruled surface over a complex curve of genus two, and study further properties of the resulting stability condition.
This stability condition $\sigma$ admits a sequence of stable objects $E_n$ of mass $1$ whose Hom spaces from a fixed object have unbounded dimension.
Motivated by this example, we state a refinement of the conjecture for derived categories of smooth projective varieties and their twisted counterparts, asserting that stability conditions satisfying the full numerical support property admit a mass--Hom bound.
\end{abstract}
\maketitle
\thispagestyle{empty}

\section{Introduction}\label{sec:intro}
\subsection{The mass--Hom bound conjecture}
Throughout this paper, we work over $\C$.
In \cite{Bridgeland2007}, Bridgeland introduced the notion of a stability condition on a triangulated category $\DD$. 
Given a stability condition $\sigma=(Z,\cP)$, each nonzero object $E\in\DD$ admits a Harder--Narasimhan (HN) filtration with semistable factors $A_1,\ldots, A_k$.
The mass of $E$ is defined by $m_{\sigma}(E):=\sum_{i=1}^k |Z(A_i)|$, 
with $m_{\sigma}(0)=0$.

The mass function provides a notion of the "size" of an object in a triangulated category.
If $\DD$ admits a split-generator $G$,
another way to measure the size of an object $E$ is through its categorical complexity $\delta_0(G,E)$, 
introduced by Dimitrov et al.\ in \cite{DHKK2014}.
They asked in \cite[Question~4.7]{DHKK2014} whether these two measures of size are equivalent.
By \cite[Proposition~3.4]{Ikeda2021}, we have $$
m_{\sigma}(E)\leq m_{\sigma}(G)\delta_0(G,E).
$$
The question is therefore whether there exists a constant $C>0$ such that $\delta_0(G,E)\leq Cm_\sigma(E)$ for every object $E\in\DD$.

When $\DD$ is a homotopy category of a smooth, proper and idempotent-complete dg-category, then $\delta_0(G,E)$ is equivalent to $\sum_{j\in\Z}\dim_{\C}\Hom(G,E[j])$, 
see \cite[Section~2.3]{DHKK2014}.
Thus the question above is equivalent to asking whether there exists a constant $C_G>0$ such that
\begin{equation}\label{eq: mass--Hom bound sum}
\sum_{j\in\Z}\dim_\C\Hom(G,E[j])\leq C_G m_{\sigma}(E)   
\end{equation}
for every object $E\in\DD$.

From a different perspective, Halpern-Leistner and Robotis \cite{HLR2025} arrived at the same question in their study of the space of augmented stability conditions.
Following \cite[Definition~2.7]{HLR2025}, we say that a stability condition $\sigma$ admits a mass--Hom bound if for every object $T\in\DD$,
there exists a constant $C_T>0$ such that
\begin{equation}\label{eq:mass-Hom bound single}
\dim_{\C}\Hom_{\DD}(T,E)\leq C_Tm_{\sigma}(E)    
\end{equation}
for every object $E\in\DD$. 
In fact, \eqref{eq: mass--Hom bound sum} and \eqref{eq:mass-Hom bound single} are equivalent by \cite[Lemma~2.8, Proposition~2.13]{HLR2025}.
They conjectured that every stability condition on a smooth and proper stable dg-category admits a mass--Hom bound \cite[Conjecture~1]{HLR2025}.
Moreover, they relate this bound to the existence of proper good moduli spaces of semistable objects of fixed class by \cite[Theorem~2.35(3)]{HLR2025}.

For our purposes, it is important to distinguish between the support property and the full numerical support property.
Recall that a stability condition $\sigma=(Z,\cP)$ satisfies the support property with respect to a class map $v:K_0(\DD)\to\Lambda$ to a finite-rank free abelian group if $Z$ factors through $v$ and there exists a constant $C>0$ such that
\[
    \|v(E)\|\leq C|Z(E)|
\]
for every $\sigma$-semistable object $E$, 
where $\|\cdot\|$ is a norm on $\Lambda_\R$.
We say that $\sigma$ satisfies the full numerical support property if it satisfies the support property with respect to the canonical class map $K_0(\DD)\twoheadrightarrow K_{\mathrm{num}}(\DD)$.

\subsection{A counterexample on Mumford's ruled surface}
In this paper, we show that the mass--Hom bound conjecture fails even for $\DD=\Db(\Coh(X))$ for some smooth projective surface $X$ over $\C$.

Our construction is based on Mumford's construction of a ruled surface with a strictly nef but not ample line bundle, 
see \cite[Chapter~I, \S10]{Hartshorne1970} and \cite[Examples~1.5.1--1.5.2]{Lazarsfeld2004}.
Fix a smooth projective connected curve $C/\C$ of genus $2$ and a rank-two vector bundle $V$ on $C$ such that
$$
\det V\simeq\OO_C, \qquad \Sym^j(V) \text{ is slope-stable for every $j\geq 1$}.
$$
Such bundles exist by \cite[Chapter~I, \S10]{Hartshorne1970}.
Set $f:X:=\PP_C(V)=\operatorname{Proj}_{C}(\Sym^{\bullet}V)\to C$, 
and let $L:=\OO_X(1)$, $H:=c_1(L)$.
Fix a fiber $F:=f^{-1}(p)$ over a closed point $p\in C$, and write $i:F\hookrightarrow X$ for the inclusion.
By \cite[Chapter~V, Proposition~2.3]{Hartshorne1977}, $\operatorname{Pic}(X)=f^*\operatorname{Pic}(C)\oplus \Z[L]$, and hence
$$
\operatorname{NS}(X)=\Z H\oplus\Z[F],
\qquad H^2=F^2=0,\quad H\cdot F=1.
$$
The key property of this construction is that $H$ is strictly nef.

The projective bundle has a natural surjection $f^*V\twoheadrightarrow L$, with $\mathrm Rf_*L^{\otimes j}\simeq\Sym^j V$ for $j\geq0$.
In particular, $H^0(X,L^{\otimes j})=0$ for $j\geq1$, 
since $\Sym^j V$ is stable of rank $j+1$ and degree zero.
The fibre $F\simeq\PP^1$ is an effective Cartier divisor with $L|_F\simeq\OO_{\PP^1}(1)$ and
$\OO_X(F)|_F\simeq\OO_F$.

Throughout this paper, we set $\mathcal{D}:=\Db(\Coh(X))$ and write $\OO_F$ also for $i_*\OO_F$.
For an object $E\in\DD$, define $$
r(E):=\ch_0(E),\qquad c(E):=\ch_1(E)=a(E)H+b(E)F,\qquad s(E):=\int_X\ch_2(E),
$$
and note that $b(E)=H\cdot c(E)$.
By the Hirzebruch--Riemann--Roch theorem, $\ch_{\mathrm{num}}$ sending $E$ to a vector $(r(E),a(E),b(E),s(E))$ induces an isomorphism
$\Knum(X)\simeq\Z^4$,
and the classes $[\OO_X]$, $[L]-[\OO_X]$, $[\OO_F]$ and $[\OO_x]$,
for any closed point $x\in X$, map to the standard
basis of $\Z^4$.
We consider the class map $$v:\Knum(X)\twoheadrightarrow\Lambda:=\Z^2,\qquad
v(E):=(r(E)-s(E),b(E)),
$$
and the central charge $$Z(E):=r(E)-s(E)+\mathrm{i}b(E).$$
We also denote by $v$ the induced map on $K_0(X)$.

For a nonzero and torsion-free sheaf $G$, set $\mu_H(G):=b(G)/r(G)$.
Since $H$ is nef and nonzero, it defines a nonzero movable curve class, so HN filtrations with respect to $\mu_H$ exist and are unique by
\cite[Corollary~2.27]{GKP2016}.
We denote its maximal and minimal HN slopes by $\mu_H^+(G)$ and $\mu_H^-(G)$, respectively.
We adopt the convention that $\mu_H^{\pm}(0)=\mp\infty$.
Consider
\[
\begin{aligned}
    \mathcal F_H
    &:=\{G\in\Coh(X):G\text{ is nonzero and torsion-free},
        \ \mu_H^+(G)\leq0\}\cup\{0\},\\
    \mathcal T_H
    &:=\{Q\in\Coh(X):
        \mu_H^-(Q/Q_{\mathrm{tor}})>0\},
\end{aligned}
\]
where $Q_{\mathrm{tor}}$ denotes the maximal torsion
subsheaf of $Q$.
The existence of HN-filtrations with respect to $\mu_H$ implies that $(\mathcal{T}_H,\mathcal{F}_H)$ is a torsion pair in $\Coh(X)$.
We denote its tilt by $\cA_H:=\langle \mathcal{F}_H[1],\mathcal{T}_H
\rangle$ as in \cite{HRS1996}.

\begin{theorem}\label{thm:main}

The pair $(Z,\cA_H)$ defines a locally finite Bridgeland stability condition $\sigma$ on $\DD$ satisfying the support property with respect to $v:K_0(X)\twoheadrightarrow\Lambda$.
For every integer $n\geq 0$, the object $E_n=L^{\otimes n}[1]$ is $\sigma$-stable of phase 1, and $$m_{\sigma}(E_n)=1,\qquad \dim_{\C}\Hom(\OO_F,E_n)=n+1.$$
In particular, $\sigma$ does not admit a mass--Hom bound.
\end{theorem}

Since $X$ is smooth projective, 
$\DD=\Perf(X)$ admits a smooth, proper and idempotent-complete dg enhancement.
Thus Theorem~\ref{thm:main} provides a counterexample to \cite[Conjecture~1]{HLR2025}, and consequently also
to their manifold-with-corners conjecture \cite[Conjecture~A]{HLR2025} by \cite[Proposition~6.4]{HLR2025}.

Moreover, $\sigma$ has infinite distance from every stability condition with the full numerical support property.
In particular, its connected component in the locally finite stability conditions contains no such stability condition.
Furthermore, every surjective class map $w:K_0(X)\twoheadrightarrow\Lambda'$ with respect to which $\sigma$ satisfies the support property has $\ker w=\ker v$, 
and hence $\rk\Lambda'=2$.

The construction also relies on strict nefness of $H$.
Let $\tau_{\eps}=(Z_\eps,\mathcal{Q}_\eps)$ be the geometric stability conditions associated with the ample class $\eps^{-\frac{1}{2}}(H+\eps F)$ via the construction of \cite[Section~2]{AB2013}.
Even after normalizing the central charges so that $Z_{\eps}\to Z$ as $\eps\to0^+$,
we have $d(\sigma,\tau_{\eps})=+\infty$ for every $\eps>0$.
We prove these assertions in Section~\ref{sec:remark}.

\subsection{The full numerical mass--Hom bound conjecture}
Yiran Cheng \cite[Theorem~A]{Cheng2026} proved that a mass--Hom bound implies the full numerical support property for numerical pre-stability conditions on projective schemes.
In fact, his argument applies to both twisted and untwisted derived categories of smooth projective varieties.
It is therefore natural to ask whether the converse holds, leading to the following weaker version of the mass--Hom bound conjecture in \cite{HLR2025}.

\begin{conjecture}\label{conj: full numerical to mass Hom bound}
Let $X$ be a smooth complex projective variety and $\alpha\in\operatorname{Br}(X)$.
Every stability condition on $\Db(\Coh(X,\alpha))$ satisfying the full numerical support property admits a mass--Hom bound.
\end{conjecture}

There is some positive evidence for this conjecture in the untwisted case. It holds for the following varieties.
\begin{itemize}
    \item Smooth projective curves, by \cite[Theorem~2.7]{Macri2007}, \cite[Theorem~1.1]{Okada2006} and \cite[Theorem~1.3]{LLLMPSZ2026}.
    \item Smooth projective surfaces with finite Albanese morphism, in particular abelian surfaces.
    By \cite[Theorem~1.1]{FLZ2022}, every full numerical stability condition on such a surface is geometric, and hence admits a mass--Hom bound by \cite[Proposition~7.6]{LLLMPSZ2026}.
    \item Abelian threefolds of N\'eron--Severi rank one, by \cite[Theorem~1.3]{FLZ2022} and \cite[Proposition~7.7]{LLLMPSZ2026}.
\end{itemize}

For an arbitrary smooth projective variety $X$ and $A\in\operatorname{Amp}(X)_{\Q}$, \cite[Theorem~1.3]{LLLMPSZ2026} and \cite[Corollary~B, Theorem~E]{Cheng2026} give a connected component $\Stab_{\mathrm{num}}^{\dagger}(\Db(X))$ containing $\Stab_A^{\dagger}(\Db(X))$,
on which every stability condition admits a mass--Hom bound.

In the twisted setting,
the author \cite[Theorem~1.1, Corollary~5.6]{ZLi2026} constructed such a component for every smooth projective variety $X$ and every $\alpha\in\operatorname{Br}(X)$.
But whether the inequality holds for every full numerical stability condition across all connected components remains open in general.

\textbf{AI disclosure.}
This result was obtained using Pharos, with instances of ChatGPT 6.2 Astra serving as workers.
Pharos is a framework for organizing multiple agents, while ChatGPT 6.2 Astra is an AI system developed by OpenAI.

This paper was prepared by carefully revising an AI-generated draft produced by Gemini 4 Neon and ChatGPT 6.2 Astra.
Gemini 4 Neon is an AI system developed by Google.
The author has independently verified all mathematical content and takes full responsibility for the mathematical content, references and any remaining errors in the final manuscript.

\textbf{Acknowledgment.}
The author is grateful to Chunyi Li for his valuable advice on this paper. 
In particular, he suggested the further discussion of the properties of $\sigma$ in Section~\ref{sec:remark} and encouraged the author to make this result public.
The author would also like to thank his supervisor, Zhiwei Zheng, for his continuous support.
 
\section{Proof of the main theorem}\label{sec:Proof}
The proof of the main theorem can be broken into three lemmas. 
First, we show that $Z$ is a stability function on $\cA_H$.
\begin{lemma}\label{lem:positivity}
    For every nonzero object $E\in\cA_H$, we have $b(E)\geq 0$.
    Moreover, if $b(E)=0$, then $\mathcal{H}^0(E)\in\Coh_0(X)$ and $$-\Re Z(E)\in\Z_{>0}.$$
    In particular, $Z$ is a stability function on $\cA_H$.
\end{lemma}

\begin{proof}
    Fix a nonzero object $E\in\cA_H$ and set $G:=\mathcal{H}^{-1}(E)\in\mathcal{F}_H$ and $Q:=\mathcal{H}^0(E)\in\mathcal{T}_H$.
    Then $E$ fits into a distinguished triangle $$
    G[1]\longrightarrow E\longrightarrow Q\stackrel{+1}{\longrightarrow}.
    $$ 
    By definition of $\cA_H$, we know $b(E)=b(Q)-b(G)\geq 0$ since $b(Q)\geq 0$ and $b(G)\leq 0$.
    If $b(E)=0$, then $b(Q)=b(G)=0$ and by the definitions of $\mathcal{T}_H,\mathcal{F}_H$ and the strict nefness of $H$, 
    we know that $Q\in\Coh_0(X)$.
    If $G$ is nonzero, it is a $\mu_H$-semistable torsion-free sheaf of slope zero.

    Since $b(G)=0$ and $H^{\perp}=\Z H$ in $\operatorname{NS}(X)$,
    we have $c(G)^2=0$. 
    If $G\neq 0$, then by \cite[Theorem~5.1]{GKP2016}, 
    $$
    2r(G)s(G)\leq c(G)^2=0.
    $$
    Hence $s(G)\leq 0$, which also holds when $G=0$.
    Therefore $-Z(E)=\operatorname{length}(Q)+r(G)-s(G)\in\Z_{>0}$,
    where the strict positivity comes from $E\neq 0$.
    As a result, $Z$ is a stability function on $\cA_H$.
\end{proof}
\begin{remark}
The essential part in the above proof is the Bogomolov--Gieseker inequality for movable curve classes in \cite[Theorem~5.1]{GKP2016}.
Although $H$ is strictly nef, it satisfies $H^2=0$ and hence is neither ample nor big, 
so the usual Bogomolov--Gieseker inequality does not directly apply.
\end{remark}

\begin{lemma}\label{lem:existence}
    The heart $\cA_H$ is Noetherian, and the pair $(Z,\cA_H)$ defines a locally finite Bridgeland stability condition on $\DD$
    satisfying the support property with respect to $v:K_0(X)\twoheadrightarrow \Lambda$.
\end{lemma}

\begin{proof}
    By Lemma~\ref{lem:positivity}, $Z$ is a stability function on $\cA_H$.
    We verify the two chain conditions in \cite[Proposition~2.4]{Bridgeland2007}.

    We first show that $\cA_H$ is Noetherian. 
    Consider a sequence of epimorphisms $$
    E_1\twoheadrightarrow E_2\twoheadrightarrow\cdots\twoheadrightarrow E_j\twoheadrightarrow E_{j+1}\twoheadrightarrow \cdots
    $$
    in $\cA_H$, and let $B_j:=\ker(E_j\twoheadrightarrow E_{j+1})$.
    Since $b$ is nonnegative and integral on $\cA_H$, $b(E_j)$ is non-increasing and eventually stabilizes.
    Hence after removing finitely many terms, we know $b(B_j)=0$ for all $j$, so $\mathcal{H}^0(B_j)$ is zero-dimensional.
    Taking the cohomology long exact sequence associated to the short exact sequence $0\to B_j\to E_j\to E_{j+1}\to 0$ in $\cA_H$ gives exact sequences
    \begin{equation}\label{eq:les 1}
    0\to \mathcal{H}^{-1}(B_j)\to \mathcal{H}^{-1}(E_j)
    \to\mathcal{H}^{-1}(E_{j+1})
    \to \mathcal{H}^0(B_j)\to \mathcal{H}^0(E_j)
    \to \mathcal{H}^0(E_{j+1})\to 0.
    \end{equation}
    In particular, $\mathcal{H}^0(E_j)\twoheadrightarrow \mathcal{H}^0(E_{j+1})$ forms a sequence of quotients of the coherent sheaf $\mathcal{H}^0(E_1)$, which eventually stabilizes since $\Coh(X)$ is Noetherian.

    Set $G_j:=\mathcal{H}^{-1}(E_j)$.
    For $j\gg 0$, the exact sequence \eqref{eq:les 1} becomes $$0\to \mathcal{H}^{-1}(B_j)\to G_j
    \to G_{j+1}
    \to \mathcal{H}^0(B_j)\to 0.$$
    Since $\mathcal{H}^0(B_j)$ is zero-dimensional, $\rk(G_j)$ is non-increasing and eventually stabilizes.
    So $\mathcal{H}^{-1}(B_j)=0$ for all sufficiently large $j$ since it is torsion-free.
    Thus $G_j\to G_{j+1}$ is injective with zero-dimensional cokernel, so it induces an isomorphism $G_j^{\vee\vee}\stackrel{\sim}{\longrightarrow} G_{j+1}^{\vee\vee}$.
    Since $G_j\hookrightarrow G_j^{\vee\vee}$, we obtain an ascending chain of subsheaves of $G_N^{\vee\vee}$ for some sufficiently large $N$, which finally stabilizes by Noetherianity.
    Consequently, $B_j=0$ for $j\gg 0$, proving that $\cA_H$ is Noetherian.

    Next, suppose that there exists a strictly descending chain $
    E_1\supsetneq E_2\supsetneq\cdots
    $ in $\cA_H$ with $\phi(E_{j+1})>\phi(E_j)$ for all $j$, where $\phi(E):=\frac{1}{\pi}\arg Z(E)$.
    As above, $b(E_j)$ eventually stabilizes, so $b(E_j/E_{j+1})=0$ for $j\gg 0$.
    By Lemma~\ref{lem:positivity}, $Z(E_{j+1})-Z(E_{j})\in\R_{>0}$.
    Since their imaginary parts coincide, we know  $\phi(E_{j+1})\leq\phi(E_j)$, which gives a contradiction.
    Thus $Z$ has the HN property.

    By \cite[Proposition~5.3]{Bridgeland2007},
    the pair $(Z,\cA_H)$ determines a slicing $\cP$. 
    Since $Z(K_0(X))=\Z+\mathrm{i}\Z$ is discrete, the resulting stability condition is locally finite by \cite[Section~5]{Bridgeland2006}.
    Finally, with respect to the standard Euclidean norm on $\Lambda_{\R}$, we have
    $\|v(E)\|=|Z(E)|$ for every $E\in\DD$, which gives the support property by definition.
\end{proof}

\begin{lemma}\label{lem:counter-example}
    Let $\sigma=(Z,\cP)$ be the stability condition constructed above.
    For every integer $n\geq0$, the object $E_n:=L^{\otimes n}[1]$ is $\sigma$-stable of phase $1$, with $m_{\sigma}(E_n)=1$.
    Moreover, for $T:=i_*\OO_F$, we have $$
    \mathrm{R}\Hom_X(T,E_n)\simeq \mathrm{R}\Gamma(\PP^1,\OO_{\PP^1}(n)).
    $$
    In particular, $\dim_{\C}\Hom_{\DD}(T,E_n)=n+1$.
\end{lemma}
\begin{proof}
The line bundle $L^{\otimes n}$ is $\mu_H$-stable of slope $nH^2=0$.
Hence $L^{\otimes n}\in\mathcal
{F}_H$ and $E_n\in\cA_H$.
Moreover, the numerical Chern character of $E_n$ is $\ch(E_n)=(-1,-nH,0)$ and hence $Z(E_n)=-1$.

Suppose that there is a short exact sequence $0\to A\to E_n\to B\to 0$ in $\cA_H$ with $A,B\neq 0$.
By Lemma~\ref{lem:positivity}, we know $b(A)=b(B)=0$, and hence $
-Z(A),-Z(B)\in\Z_{>0}$.
This yields the contradiction $$
1=-Z(E_n)=-Z(A)-Z(B)\geq 2.
$$
Thus $E_n$ is simple in $\cA_H$, and in particular is $\sigma$-stable of phase $1$ with $m_\sigma(E_n)=1$.

On the other hand, since $F$ is an effective Cartier divisor, we have a short exact sequence $$
0\to\OO_X(-F)\to\OO_X\to i_*\OO_F\to 0.
$$
Applying $\mathbf{R}\mathcal{H}om_X(-,E_n)$, we obtain $\mathbf{R}\mathcal{H}om_X(i_*\OO_F,E_n)\simeq  i_*(L^{\otimes n}(F)|_F)$.
Since $L|_F\simeq\OO_{\PP^1}(1)$ and $\OO_X(F)|_F\simeq\OO_F$,
it follows that 
$$
    \mathbf{R}\Hom_X(i_*\OO_F,E_n)
    \simeq \mathbf{R}\Gamma(F,L^{\otimes n}(F)|_F)
    \simeq \mathbf{R}\Gamma (\PP^1,\OO_{\PP^1}(n)).
$$
Taking degree-zero cohomology gives $\dim_{\C}\Hom_{\DD}(T,E_n)=n+1$, as desired.
\end{proof}

\begin{proof}[Proof of Theorem~\ref{thm:main}]
The first assertion follows from Lemma~\ref{lem:existence}, while the remaining assertions follow from Lemma~\ref{lem:counter-example}.
In particular, for the fixed object $T=\OO_F$, we have
    \[
        \frac{\dim_{\C}\Hom_{\DD}(T,E_n)}{m_\sigma(E_n)}
        =n+1\longrightarrow+\infty.
    \] 
    Thus $\sigma$ does not admit a mass--Hom bound, providing a counterexample to \cite[Conjecture~1]{HLR2025}.
\end{proof}

\begin{remark}
    This stability condition $\sigma$ does not satisfy the full numerical support property.
    Indeed, under the isomorphism $\Knum(X)\simeq \Z\oplus\operatorname{NS}(X)\oplus\Z$, we have $[E_n]=(-1,-nH,0)$, so for any norm on $\Knum(X)_{\R}$, the norm of $[E_n]$ tends to infinity as $n\to\infty$, but $|Z(E_n)|=1$, so the full numerical support property fails.
\end{remark}

\section{Further properties of this example}
\label{sec:remark}

In this section, we prove some properties of the support lattice and the connected component of the stability condition $\sigma$ constructed in Theorem~\ref{thm:main}.
Throughout, $\Stab(\DD)$ denotes the space of locally
finite stability conditions in the sense of
\cite{Bridgeland2007}.

We first observe that $\sigma$ is geometric.
Indeed, $\OO_x\in \cA_H$ and $Z(\OO_x)=-1$.
Since every nonzero $A\in\cA_H$ with $b(A)=0$ satisfies $Z(A)\in \Z_{<0}$ by Lemma~\ref{lem:positivity}, $\OO_x$ is simple in $\cA_H$ and hence $\sigma$-stable of phase $1$.
Although $\sigma$ is geometric, it lies at infinite distance from every $\tau\in\Stab(\DD)$ satisfying the full numerical support property.
Indeed, since $\|[E_n]\|\to +\infty$, the full numerical support property gives $m_{\tau}(E_n)\to +\infty$ but $m_{\sigma}(E_n)$ remains $1$ for every $n\geq 0$.
In particular, the connected component $\Sigma$ of $\Stab(\DD)$ containing $\sigma$ contains no stability condition satisfying the full numerical support property,
since the generalized metric induces the topology on $\Stab(\DD)$ by \cite[Proposition~8.1]{Bridgeland2007}.

By \cite[Theorem~1.2]{Bridgeland2007}, 
the central charge map $\Sigma\to V(\Sigma)$ is a local homeomorphism, where the deformation space $V(\Sigma)$ parametrizes the possible local deformations of the central charge.
Recall from \cite[Section~6]{Bridgeland2007} that the deformation space $V(\Sigma)$ is the space of $U\in\Hom_{\Z}(K_0(X),\C)$ such that $$\|U\|_{\sigma}:=\sup_{\substack{E\neq0\\ E\text{ is }\sigma\text{-semistable}}} \frac{|U(E)|}{|Z(E)|}<+\infty.$$
The following result shows that
all deformations of $\Sigma$ are constrained by the rank $2$ lattice $\Lambda$, rather than the full numerical Grothendieck group $\Knum(X)$.
\begin{proposition}\label{prop:component}
    The deformation space of $\Sigma$ is $V(\Sigma)=v^*\Hom_{\Z}(\Lambda,\C)$.
    In particular, $\Sigma$ is a complex manifold of dimension $2$.
\end{proposition}
\begin{proof}
    Since $\sigma$ satisfies the support property with respect to $v$, we know $v^*\Hom_{\Z}(\Lambda,\C)\subseteq V(\Sigma)$. It remains to prove the reverse inclusion.
    
    \textit{Step 1: }For any $U\in V(\Sigma)$, we first show that $U$ factors through $\Knum(X)$.
    As a basic fact, we know $K_0(X)=f^*K_0(C)\oplus [L]\cdot f^*K_0(C)$, where $K_0(C)\simeq \Z\oplus \operatorname{Pic}(C)$, see \cite[Proposition~8.2.1, Theorem~8.5]{Weibel2013}.
    It follows that the kernel of $K_0(X)\twoheadrightarrow \Knum(X)$ is generated by the classes $$
    [L^{\otimes j}\otimes f^*P]-[L^{\otimes j}],
    \qquad \text{where $j\in\left\{0,1\right\}$ and $P\in\operatorname{Pic}^0(C)$.}
    $$ 
    Indeed, these two families of classes are numerically trivial, and the quotient of $K_0(X)$ by the subgroup they generate is free of rank four, maps onto $\Knum(X)$, and is therefore equal to $\Knum(X)$.
    
    For every $k\geq 0$, the line bundle $L^{\otimes j}\otimes f^*P^{\otimes k}$ has $\mu_H$-slope zero and central charge $1$.
    By Lemma~\ref{lem:positivity}, $L^{\otimes j}\otimes f^*P^{\otimes k}[1]$ is $\sigma$-stable of mass $1$.
    Consequently, $$
    |U(L^{\otimes j}\otimes f^*(P^{\otimes k}))|
    \leq\|U\|_\sigma\text{ for every $k\geq 0$.}
    $$
    On the other hand, we know  $[P^{\otimes k}]-[\OO_C]=k([P]-[\OO_C])$, and hence \[
    U(L^{\otimes j}\otimes f^*(P^{\otimes k}))
    =U(L^{\otimes j})
    +k\bigl(U(L^{\otimes j}\otimes f^*P)-U(L^{\otimes j})\bigr).
\]
Letting $k\to+\infty$, we obtain
$U(L^{\otimes j}\otimes f^*P)=U(L^{\otimes j})$ for every $j\in\{0,1\}$ and $P\in\operatorname{Pic}^0(C)$.
Thus $U$ factors through $\Knum(X)$. 
In the following we regard $U$ as a homomorphism from $\Knum(X)$ to $\C$.

\textit{Step 2: }
Under the identification of $\Knum(X)$ with $\Z^4$, $\ker v$ is generated by $$u_1=(0,1,0,0),\qquad u_2=(1,0,0,1).$$
It suffices to show that $U(u_1)=0$ and $U(u_2)=0$. 
Since $\ch_{\mathrm{num}}(E_n)=(-1,-n,0,0)$ and $m_\sigma(E_n)=1$, 
the inequality $|U(E_n)|\leq\|U\|_\sigma$ for every $n\geq 0$
implies $U(u_1)=0$.
It remains to show that $U(u_2)=0$.

For any integer $m\geq 1$, choose a connected cyclic \'etale cover $\pi_m:C_m\to C$ of degree $m$ and a line bundle $M_m$ of degree $1$ on $C_m$.
Set $W_m:=(\pi_m)_*M_m$, which is a vector bundle of rank $m$.
By Galois base change, we know $$
\pi_m^*\pi_{m*}M_m=\bigoplus_{g\in\operatorname{Gal}(C_m/C)}g^*M_m.
$$
Taking degrees gives $\deg(\pi_m^*W_m)=m$, so $\deg(W_m)=1$.

We claim that $f^*W_m$ is $\mu_H$-semistable. 
Let $X_m:=X\times_C C_m$ and denote the natural projections by $q_m:X_m\to X$ and $f_m:X_m\to C_m$.
Setting $H_m:=q_m^*H$, we have $$
q_m^*f^*W_m\simeq    \bigoplus_{g\in\operatorname{Gal}(C_m/C)}f_m^*(g^*M_m).
$$
Each summand $f_m^*(g^*M_m)$ is a line bundle with $\mu_{H_m}$-slope $1$, so we know $q_m^*f^*W_m$ is $\mu_{H_m}$-semistable of slope $1$.
Hence $f^*W_m$ is $\mu_H$-semistable of slope $\frac{1}{m}$.

Set $B_m:=L^{\otimes m}\otimes f^*W_m$. 
Since $H^2=0$, $B_m$ is also $\mu_H$-semistable of slope $\frac{1}{m}$, and hence $B_m\in\mathcal{T}_H\subseteq \cA_H$.
A direct computation gives $$
\ch_{\mathrm{num}}(B_m)=(m,m^2,1,m),\qquad Z(B_m)=\mathrm{i}.
$$
\textit{Step 3: }
We claim that $B_m$ is $\sigma$-stable.
Consider a short exact sequence $0\to A\to B_m\to Q\to 0$ in $\cA_H$ with $A,Q\neq 0$.
By Lemma~\ref{lem:positivity}, we know either $b(A)=0$ and $b(Q)=1$ or $b(A)=1$ and $b(Q)=0$.

In the first case, $\mathcal{H}^0(A)$ is zero dimensional by Lemma~\ref{lem:positivity}. Since $B_m$ is torsion free, we have $$\Hom_{\DD}(\mathcal{H}^0(A),B_m)=0,\qquad \Hom(\mathcal{H}^{-1}(A)[1],B_m)=0.$$
So $\Hom_{\DD}(A,B_m)=0$, a contradiction.
In the second case, $b(Q)=0$ implies $Z(Q)\in\Z_{<0}$, so $Z(A)=Z(B_m)-Z(Q)$ satisfies $0<\arg Z(A)<\frac{\pi}{2}=\arg Z(B_m)$. 
Thus $B_m$ is $\sigma$-stable of phase $\frac{1}{2}$ and mass $1$, so $|U(B_m)|\leq \|U\|_{\sigma}$.

Set $e_b=(0,0,1,0)$.
Since $U(u_1)=0$, we have $|U(B_m)|=|mU(u_2)+U(e_b)|\leq\|U\|_{\sigma}$ for every $m\geq 1$.
Letting $m\to+\infty$, we obtain $U(u_2)=0$.
Thus $U$ vanishes on $\ker v$ and hence factors through $v$.
This proves the reverse inclusion.
\end{proof}

As a result, if $\sigma$ satisfies the support property with respect to a surjective class map $w:K_0(X)\twoheadrightarrow\Lambda'$, then $\rk\Lambda'=2$.
In particular, $\sigma$ does not satisfy the full numerical support property.

\begin{corollary}\label{cor:support-lattice}
Let $\Lambda'$ be a finite-rank free abelian group and $w:K_0(X)\twoheadrightarrow \Lambda'$ a surjective class map.
If $Z$ factors through $w$ and $\sigma$ satisfies the support property with respect to $w$, then $\ker w=\ker v$ and $\rk\Lambda'=2$.
\end{corollary}

\begin{proof}
Since $\sigma$ satisfies the support property with respect to $w$,
for any $\ell\in \Hom_\Z(\Lambda',\C)$, we have $\|\ell\circ w\|_{\sigma}<+\infty$.
By Proposition~\ref{prop:component}, we have $\ell\circ w\in v^*\Hom_{\Z}(\Lambda,\C)$.
In particular, $\ell\circ w$ vanishes on $\ker v$ for all $\ell$.
Since $\Hom_{\Z}(\Lambda',\C)$ separates points of $\Lambda'$, meaning that for any nonzero element $u$ in $\Lambda'$, there exists $\ell'\in\Hom_\Z(\Lambda',\C)$ such that $\ell'(u)\neq 0$, we obtain $\ker v\subseteq \ker w$.

Conversely, since $Z$ factors through $w$, we have $\ker w\subseteq \ker Z=\ker v$. 
Therefore $\ker w=\ker v$. 
Since both class maps are surjective, we conclude that $\Lambda'\simeq \Lambda$ and hence $\rk\Lambda'=2$.
\end{proof}

We conclude by comparing $\sigma$ with the standard geometric stability conditions associated with ample classes approaching $H$. 
For $\eps>0$, set $H_\eps:=H+\eps F$, which is ample by the Nakai--Moishezon criterion.

Set $\omega_\eps:=\eps^{-1/2}H_\eps$, so that $\omega_{\eps}^2=2$.
By the standard surface construction \cite[Section~2]{AB2013}, 
there is a geometric stability condition with central charge
\[
    \widetilde Z_\eps(E)=-s(E)+\frac{\omega_\eps^2}{2}r(E)+\mathrm{i}\omega_\eps\cdot c(E).
\]
Using the $\widetilde{\mathrm{GL}}_2^+(\R)$-action \cite[Lemma~8.2]{Bridgeland2007}, 
we rescale the imaginary part by $\sqrt{\eps}$ and obtain a geometric stability condition $\tau_\eps=(Z_\eps,\mathcal Q_\eps)$
with central charge
\[
    Z_\eps(E)=r(E)-s(E)
    +\mathrm{i}(b(E)+\eps a(E)).
\]
In particular, $Z_\eps\to Z$ in
$\Hom_\Z(\Knum(X),\C)$ as $\eps\to0^+$. 

Nevertheless, for every fixed $\eps>0$, we have $ m_{\tau_\eps}(E_n)\geq|Z_\eps(E_n)|=\sqrt{1+\eps^2n^2}.$
Since $m_\sigma(E_n)=1$, it follows that $d(\sigma,\tau_\eps)=+\infty$.
Thus the family $\tau_\eps$ does not converge to $\sigma$,
even though the corresponding central charges $Z_\eps$ converge to $Z$.
\bibliographystyle{amsalpha}
\bibliography{reference}

\end{document}